\documentclass[preprint,12pt,a4paper,nopreprintline]{elsarticle}
\usepackage[T1]{fontenc}
\usepackage[utf8]{inputenc}
\usepackage{lmodern}
\usepackage{amsmath,amssymb,amsthm,mathtools,mathrsfs}
\usepackage{microtype}
\usepackage{xcolor}
\usepackage[colorlinks=true,linkcolor=blue!55!black,
citecolor=blue!55!black,urlcolor=blue!55!black]{hyperref}
\numberwithin{equation}{section}

\newtheorem{theorem}{Theorem}[section]
\newtheorem{lemma}[theorem]{Lemma}
\newtheorem{proposition}[theorem]{Proposition}

\newtheorem{remark}[theorem]{Remark}
\newtheorem{definition}{Definition}[section]

\newcommand{\N}{\mathbb N}

\newcommand{\A}{\mathcal A}

\newcommand{\dtrdeg}{\operatorname{dtrdeg}}

\newcommand{\C}{\mathbb{C}}
\newcommand{\Z}{\mathbb{Z}}
\newcommand{\calZ}{\mathcal{Z}}
\newcommand{\calG}{\mathcal{G}}

\biboptions{numbers,square}
\journal{Journal of Mathematical Analysis and Applications}
\makeatletter
\let\ps@pprintTitle\ps@plain
\makeatother

\begin{document}
	\begin{frontmatter}
		
		\title{Joint algebraic independence of translated derivatives of the
			Riemann zeta and Gamma functions}
		
		\author[nankai]{Zimeng Ma\corref{cor1}}
		\ead{1120260035@mail.nankai.edu.cn}
		\author[brasilia]{Diego Marques}
		\ead{diego@mat.unb.br}
		\author[lpmc]{Xiao Yao}
		\ead{yaoxiao@nankai.edu.cn}
		\cortext[cor1]{Corresponding author.}
		
		\affiliation[nankai]{
			organization={School of Mathematical Sciences, Nankai University},
			city={Tianjin},
			postcode={300071},
			country={P.R. China}}
		
		\affiliation[brasilia]{
			organization={Departamento de Matem\'atica, Universidade de Bras\'ilia},
			city={Bras\'ilia},
			postcode={70910-900},
			country={Brazil}}
		
		\affiliation[lpmc]{
			organization={School of Mathematical Sciences and LPMC, Nankai University},
			city={Tianjin},
			postcode={300071},
			country={P.R. China}}
		
		\begin{abstract}
			We establish the joint algebraic differential--difference independence of the Riemann zeta and Euler gamma functions when the zeta shifts are pairwise distinct and no two gamma shifts differ by an integer. This result extends the classical differential transcendence
			results of H\"older for $\Gamma$ and Hilbert for $\zeta$,
			as well as Ostrowski's differential--difference independence
			result for real translates of $\zeta$.
			For the zeta family, it removes the distinct-real-parts
			restriction in the result of Shapiro and Sparer and strengthens
			Chiang and Feng's
			shift-independence theorem by allowing arbitrary derivatives.
		\end{abstract}
		
		
	\end{frontmatter}
	
	\section{Introduction and main results}
	
	It is well known that the Euler gamma function is given by
	\[
	\Gamma(s)
	=
	\int_{0}^{\infty} t^{s-1}e^{-t}\,dt,
	\qquad
	\operatorname{Re}(s)>0,
	\]
	and admits a meromorphic continuation to the whole complex plane.
	In 1886, H\"older~\cite{Holder1887} proved that $\Gamma,\Gamma',\ldots,\Gamma^{(n)}$ are algebraically independent over $\C(s)$.

	In his 1900 address on mathematical problems, Hilbert~\cite{Hilbert1901} observed that the algebraic differential transcendence of the Riemann zeta function follows from H\"older's theorem via the functional equation \begin{equation*}	
		\zeta(1-s)
		=
		2^{1-s}\pi^{-s}
		\cos\left(\frac{\pi s}{2}\right)\Gamma(s)\zeta(s).
	\end{equation*} The details were supplied by Stadigh in his thesis~\cite{Stadigh1902}. In 1920, Ostrowski used a Dirichlet-series method to obtain more general differential and differential–difference transcendence results, including those involving real shifts of the zeta function

	These classical ideas had a lasting influence on the subsequent development of
	algebraic differential and difference independence for special functions; see, for example,  \cite{Rubel1983, Rubel1989}. This point of view has since been developed
	much further, notably through parameterized difference Galois theory and its
	$q$-difference and related extensions; see, for example,
	\cite{AdamczewskiDreyfusHardouin2021,AdamczewskiDreyfusHardouinWibmer2024,DiVizioHardouin2020,HardouinSinger}.
	On the other hand, the pioneering work of Bank and Kaufman
	\cite{BankKaufman1976,BankKaufman1978,BankKaufman1979}
	extended H\"older's theorem and revealed connections between
	algebraic differential equations and Nevanlinna theory.
	
	Liao and Yang \cite{LiaoYang2003} obtained an early result
	on joint algebraic independence by proving that $\Gamma$
	and $\zeta$ are algebraically independent over $\C(s)$. The above functional equation relating $\zeta$ and $\Gamma$
	involves the argument $1-s$, it does not provide an algebraic
	relation among function families involving only shifts of $s$.
	Markus \cite{Markus2007} initiated the systematic study of the
	joint algebraic differential independence of $\Gamma$ and $\zeta$
	and formulated Markus's conjecture: $\zeta$ and $\Gamma$ are
	differentially algebraically independent over $\C$.
	Equivalently, for any nonnegative integers $u,v$,
	there is no nonzero polynomial
	$P\in\C[X_0,\ldots,X_u,Y_0,\ldots,Y_v]$ such that
	\[
	P\bigl(\zeta,\zeta',\ldots,\zeta^{(u)},
	\Gamma,\Gamma',\ldots,\Gamma^{(v)}\bigr)\equiv0.
	\]

	Substantial progress was made by Li and Ye
	\cite{LiYe2008,LiYe2010,LiYe2011,LiYe2016}.
	They combined Voronin's density theorem for the Riemann zeta
	function and its derivatives with asymptotic analysis of the
	gamma function and its derivatives. Using this approach, they
	ruled out a range of possible algebraic differential relations,
	providing an effectiv
	method for studying Markus's
	conjecture.
	In particular, Li and Ye \cite{LiYe2010} proved that, for every
	nonnegative integer $m$, the functions
	$\zeta(s),\zeta'(s),\ldots,\zeta^{(m)}(s)$ and
	$\Gamma(s),\Gamma'(s),\Gamma''(s)$
	are algebraically independent over $\C$.
	Han and Liu \cite{HanLiu2021} subsequently obtained related
	extensions by considering certain higher derivatives of $\Gamma$.
	Chen and Wang \cite{ChenWang2021} also studied the differential
	and difference independence of $\Gamma$ and $\zeta$.
	
	Wang and Yao \cite{WangYao2024} resolved Markus's conjecture
	and also proved its difference analogue. Specifically, they
	showed that
	$\zeta(s+a_1),\ldots,\zeta(s+a_m)$ and
	$\Gamma(s+b_1),\ldots,\Gamma(s+b_n)$
	are algebraically independent over $\C(s)$ when the $a_i$
	are pairwise distinct and $b_\mu-b_\nu\notin\Z$ for
	$\mu\ne\nu$.
	Building on the classical ideas of Bank and Kaufman,
	L{\"u} \cite{Lu2025} established a more general Markus-type
	theorem for meromorphic solutions of first-order difference
	equations. Further related extensions were obtained in
	\cite{LuJiang2025,LuMaCao2026}.
	
	For the gamma function, the corresponding
	differential--difference independence result follows from
	difference Galois theory.
	Hardouin \cite{Hardouin2008} established criteria for the
	algebraic independence of solutions of diagonal linear
	difference systems and their derivatives.
	Hardouin and Singer \cite{HardouinSinger} subsequently
	established a differential Galois theory for linear difference
	equations to study differential algebraic relations among
	their solutions.
	In particular, Hardouin
	\cite[Corollary~4.4(2)]{Hardouin2008} proved the
	differential--difference independence result for translates
	of the gamma function.
	This result also follows from Hardouin and Singer
	\cite[Corollary~3.3]{HardouinSinger}.
	It is also a special case of Di Vizio and Pellarin
	\cite[Theorem~A]{DiVizioPellarin2026}, obtained by taking the
	algebraic functions in their theorem to be constants.
	The precise statement is given in Theorem~\ref{thm:gamma}.

	On the difference--differential side, Ostrowski \cite{Ostrowski1920}
	considered real translations of the Riemann zeta function and allowed
	derivatives of the translated functions. Shapiro and Sparer
	\cite{ShapiroSparer} subsequently developed a more general
	Dirichlet-series approach which, in particular, yields algebraic
	differential--difference independence for complex translates whose
	translation parameters have pairwise distinct real parts. In the special
	case where no derivatives are involved, Chiang and Feng
	\cite{ChiangFeng2006} proved the algebraic independence of arbitrary
	pairwise distinct complex translates of $\zeta$, even with meromorphic
	coefficients $\phi$ satisfying $T(r,\phi)=o(r)$, where $T$ denotes the
	Nevanlinna characteristic. Alternative proofs of
	the constant-coefficient case were later given by Yuan \cite{YuanMO2020} and Tao
	\cite{TaoMO2020}, based respectively on Euler-product arguments and
	probabilistic number-theoretic methods.

	The preceding results lead to the problem of joint algebraic
	differential--difference independence of the Riemann zeta function and
	the Euler gamma function. To formulate the problem precisely, let
	$M_1,\ldots,M_m$ and $N_1,\ldots,N_n$
	be fixed nonnegative integers, and let
	$a_1,\ldots,a_m$ and $b_1,\ldots,b_n$
	be complex numbers. Define
	\begin{equation}
		\calZ
		=
		\left\{
		\zeta^{(r)}(s+a_i):
		1\le i\le m,\ 0\le r\le M_i
		\right\},
		\label{eq:zeta-family}
	\end{equation}
	and
	\begin{equation}
		\calG
		=
		\left\{
		\Gamma^{(q)}(s+b_\nu):
		1\le \nu\le n,\ 0\le q\le N_\nu
		\right\}.
		\label{eq:gamma-family}
	\end{equation}
	The natural question is whether the two families $\calZ$ and $\calG$
	are jointly algebraically independent, subject only to the unavoidable
	relations among integer translates of the gamma function arising from
	$\Gamma(s+1)=s\Gamma(s)$.
	Equivalently, one expects algebraic independence once the zeta shifts are
	pairwise distinct and
	$b_\mu-b_\nu\notin\mathbb Z$ for $\mu\ne\nu$.
	We answer this question affirmatively.
	In this paper, we prove the following theorem.
	\begin{theorem}[Main theorem]
		\label{thm:main}
		Let $a_1,\ldots,a_m\in\C$ be pairwise distinct, and let
		$b_1,\ldots,b_n\in\C$ satisfy
		$b_\mu-b_\nu\notin\Z$ for $\mu\ne\nu$.
		Then the family $\calZ\cup\calG$ is algebraically independent over $\C(s)$.
	\end{theorem}

	\begin{remark}
		The approach in this paper admits a natural extension
		to a broader class of functions. More precisely, under suitable
		conditions on $R\in\mathbb{C}(s)^\times$ and the shifts
		$b_1,\ldots,b_n$, the conclusion of Theorem~\ref{thm:main}
		remains valid with $\zeta$ and $\Gamma$ replaced, respectively,
		by a nonconstant member $f$ of the Selberg class and a nonzero
		meromorphic solution $g$ of $
		g(s+1)=R(s)g(s).$
	\end{remark}

	To prove Theorem~\ref{thm:main}, we first establish the following theorem.

	\begin{theorem}
		\label{thm:zeta}
		Let $a_1,\ldots,a_m\in\C$ be $m$ pairwise distinct complex numbers. Then the family $\calZ$
		defined in \eqref{eq:zeta-family} is algebraically independent over $\C(s)$.
	\end{theorem}
	
	Theorem~\ref{thm:zeta} extends the earlier translated-derivative results
	of Ostrowski \cite{Ostrowski1920} and Shapiro and Sparer~\cite{ShapiroSparer} by simultaneously
	allowing arbitrary pairwise distinct complex shifts and arbitrary prescribed
	finite orders of derivatives. In particular, it removes the restriction
	on the real parts of the translation parameters in the result of
	Shapiro and Sparer. It also recovers the rational-coefficient case of
	the algebraic independence of complex translates proved by Chiang and
	Feng~\cite{ChiangFeng2006}; the constant-coefficient case was later
	reproved independently by Yuan~\cite{YuanMO2020} and
	Tao~\cite{TaoMO2020} using quite different methods.
	
	We also need the following result for the gamma function.
	\begin{theorem}[\cite{Hardouin2008, HardouinSinger}]
		\label{thm:gamma}
		Let $b_1,\ldots,b_n\in\C$ satisfy
		$b_\mu-b_\nu\notin\Z$ for $\mu\ne\nu$.
		Then
		\[
		\Gamma(s+b_1),\ldots,\Gamma(s+b_n)
		\]
		are differentially algebraically independent over $\C(s)$. Consequently, for
		arbitrary nonnegative integers $N_1,\ldots,N_n$, the family $\calG$ defined
		in \eqref{eq:gamma-family} is algebraically independent over $\C(s)$.
	\end{theorem}
	
	To prove Theorem~\ref{thm:main}, we show that $\calG$ is algebraically
	independent over the field $K_{\zeta}$ generated by the integer
	translates of the functions in $\calZ$. Combined with
	Theorem~\ref{thm:zeta}, this yields Theorem~\ref{thm:main}.
	
	The paper is organized as follows. Section~\ref{sec:preliminaries} presents the preliminary
	results needed in the subsequent sections. In Section~\ref{sec:zeta-proof}, we prove Theorem~\ref{thm:zeta} by applying the
	Shapiro--Sparer criterion to the algebra of arithmetic functions
	under Dirichlet convolution. Section~\ref{sec:gamma-proof} gives a short proof of Theorem~\ref{thm:gamma}
	using the Hardouin--Singer criterion and an analysis of rational
	difference equations. In Section~\ref{sec:joint-proof}, we prove that  $\calG$ is algebraically independent over $K_{\zeta}$ and complete the proof
	of Theorem~\ref{thm:main}.

	
	\section{Preliminaries}
	\label{sec:preliminaries}
	
	In this section, we present the algebraic and analytic preliminaries needed for the proof of
	Theorem~\ref{thm:zeta}.
	
	\subsection{Arithmetic functions and Shapiro-Sparer's criterion}
	
	For the proof of Theorem~\ref{thm:zeta}, we use the convolution algebra
	of arithmetic functions. Let
	$\A=\{f:\N\to\C\}$
	be the set of all complex-valued arithmetic functions. For
	$f,g\in\A$, define their Dirichlet convolution by
	\begin{equation}\label{eq:dirichlet-convolution}
		(f*g)(n)
		=
		\sum_{d\mid n}
		f(d)g\!\left(\frac nd\right).
	\end{equation}
	With pointwise addition and Dirichlet convolution, $\A$ is a
	commutative $\C$-algebra. The identity element for Dirichlet convolution is the arithmetic
	function
	\[
	\delta_1(n)=
	\begin{cases}
		1, & n=1,\\
		0, & n>1.
	\end{cases}
	\]
	We identify each scalar $c\in\C$ with $c\delta_1\in\A$.
	For $f\in\A$, define its convolution powers by
	$f^{*0}=\delta_1$ and $f^{*(r+1)}=f^{*r}*f$ for $r\geq0$.
	For a polynomial
	\[
	P(\mathbf X)
	=
	\sum_{\boldsymbol\alpha\in\mathbb Z_{\geq0}^{N}}
	c_{\boldsymbol\alpha}
	X_1^{\alpha_1}\cdots X_N^{\alpha_N}
	\in\C[X_1,\ldots,X_N],
	\]
	where only finitely many coefficients are nonzero, put
	\[
	P_*(f_1,\ldots,f_N)
	=
	\sum_{\boldsymbol\alpha}
	c_{\boldsymbol\alpha}
	\bigl(
	f_1^{*\alpha_1}*\cdots*f_N^{*\alpha_N}
	\bigr).
	\]
	In particular, the constant term of $P$ contributes
	$c_{\mathbf 0}\delta_1$.
	
	\begin{definition}
		Arithmetic functions $f_1,\ldots,f_N\in\A$ are
		\emph{algebraically independent over $\C$} if
		\[
		P_*(f_1,\ldots,f_N)=0
		\quad\Longrightarrow\quad
		P=0
		\]
		for every $P\in\C[X_1,\ldots,X_N]$, where the equality on the
		left means equality with the zero arithmetic function.
	\end{definition}
	
	Throughout the arithmetic-function arguments, polynomial expressions
	and determinants with entries in $\A$ are evaluated using Dirichlet
	convolution as multiplication.
	
	\begin{lemma}\label{lem:A-integral-domain}
		The convolution algebra $\A$ is an integral domain of characteristic
		zero.
	\end{lemma}
	
	\begin{proof}
		It is immediate that $\A$ has characteristic zero. Let
		$f,g\in\A$ be nonzero, and set
		$m=\min\{n\ge1:f(n)\ne0\}$ and $r=\min\{n\ge1:g(n)\ne0\}$.
		By \eqref{eq:dirichlet-convolution},
		\[
		(f*g)(mr)
		=
		\sum_{d\mid mr}
		f(d)g\left(\frac{mr}{d}\right).
		\]
		If
		$f(d)g\left(\frac{mr}{d}\right)\neq0$,
		then, by the definitions of $m$ and $r$,
		$d\geq m$ and $\frac{mr}{d}\geq r$,
		Therefore  $d=m$. 
		$(f*g)(mr)=f(m)g(r)\neq0$;
		thus $f*g\neq0$, so $\A$ has no zero divisors.
	\end{proof}
	
	For \(f\in\mathcal A\), let
	\begin{equation*}
		\mathcal D(f)(s)=\sum_{n=1}^{\infty}f(n)n^{-s}.
	\end{equation*}
	The definition of Dirichlet convolution gives
	$\mathcal D(f*g)=\mathcal D(f)\mathcal D(g)$.
	Thus, \(\mathcal D\) identifies \(\mathcal A\) with the
	\(\mathbb C\)-algebra of formal Dirichlet series. 
	
	We use the following fact in our discussion. 
	\begin{lemma}
		Arithmetic functions $f_1,\ldots,f_N\in\A$ are
		algebraically independent over $\C$ if and only if $\mathcal{D}(f_1),\ldots,\mathcal{D}(f_N)$ are algebraically independent over $\C$.
	\end{lemma}
	
	We next introduce the derivations needed for the proof of Theorem ~\ref{thm:zeta}. For each prime \(p\), let \(X_p\) be a formal variable. We represent an arithmetic function \(f\) by the formal series
	\[
	\Phi(f)=\sum_{n\ge1}f(n)X^n,
	\qquad
	X^n:=\prod_{p\in\mathbb P}X_p^{v_p(n)},
	\]
	where \(v_p(n)\) is the exponent of \(p\) in the prime factorization of \(n\).
	Unique factorization and the definition of Dirichlet convolution imply
	that
	$\Phi(f*g)=\Phi(f)\Phi(g)$.
	
	For each prime \(p\), define an operator \(\partial_p\) on \(\mathcal A\) by \((\partial_p f)(n)=(v_p(n)+1)f(np)\). Under the representation \(\Phi\), we have
	\begin{equation}\label{eq:p-derivation-formal-partial}
		\Phi(\partial_p f)
		=
		\frac{\partial}{\partial X_p}\Phi(f).
	\end{equation}
	Thus, \(\partial_p\) is a \(\mathbb C\)-linear derivation of \(\mathcal A\).
	
	The map \(\varepsilon_1:\mathcal A\to\mathbb C\), defined by \(\varepsilon_1(f)=f(1)\), is a \(\mathbb C\)-algebra homomorphism satisfying \(\varepsilon_1(\partial_p f)=f(p)\). Since \(\mathcal A\) is an integral domain, each \(\partial_p\) extends uniquely to a derivation of its fraction field \(E=\operatorname{Frac}(\mathcal A)\).

	The algebraic independence argument relies on the following criterion
	of Shapiro and Sparer \cite[Theorem~3.1]{ShapiroSparer}.

	\begin{theorem}\label{thm:shapiro-sparer}
		Let $R$ be an integral domain of characteristic zero, let
		$K=\operatorname{Frac}(R)$, and let
		$D_1,\ldots,D_N$ be derivations of $R$, extended to $K$. Put
		\begin{equation*}
			C_\Delta
			=
			\bigcap_{j=1}^{N}\ker_KD_j.
		\end{equation*}
		If $f_1,\ldots,f_N\in R$ satisfy
		\begin{equation*}
			\det(D_jf_i)_{1\le j,i\le N}\ne0,
		\end{equation*}
		then $f_1,\ldots,f_N$ are algebraically independent over $C_\Delta$.
	\end{theorem}
	
	In our application,
	$R=\A$, $K=E$, and $D_j=\partial_{p_j}$.
	For \(\alpha\in\mathbb C\) and \(k\in\mathbb Z_{\geq 0}\), define
	\begin{equation*}
		f_{\alpha,k}(n)=(-\log n)^k n^{-\alpha}.
	\end{equation*}
	Whenever \(\operatorname{Re}(s+\alpha)>1\), we have
	\begin{equation*}
		\mathcal D(f_{\alpha,k})(s)
		=
		\sum_{n=1}^{\infty}(-\log n)^k n^{-s-\alpha}
		=
		\zeta^{(k)}(s+\alpha).
	\end{equation*}
	
	By Lemma~\ref{lem:A-integral-domain} and \eqref{eq:p-derivation-formal-partial}, we have
	\begin{equation}\label{eq:C-contained-common-kernel}
		\mathcal{D}^{-1}(\C)
		\subseteq
		\bigcap_{j=1}^{N}\ker_E\partial_{p_j},
	\end{equation}
	since every $\partial_p$ annihilates the constant arithmetic functions.
	
	


	
	\section{Proof of Theorem~\ref{thm:zeta}}
	\label{sec:zeta-proof}
	\begin{lemma}\label{lem:prime-evaluation}
		Let $f_1,\ldots,f_N\in\A$. Suppose that there exist distinct primes
		$p_1,\ldots,p_N$ such that
		\begin{equation}\label{eq:prime-evaluation-det}
			\det\bigl(f_i(p_j)\bigr)_{1\le j,i\le N}\ne0.
		\end{equation}
		Then $\det\bigl(\partial_{p_j}f_i\bigr)_{1\le j,i\le N}\ne0$ in $\A$. Consequently, $f_1,\ldots,f_N$ are algebraically independent
		over $\C$.
	\end{lemma}
	
	\begin{proof}
		Since $\varepsilon_1$ is a $\mathbb{C}$-algebra homomorphism and
		$\varepsilon_1(\partial_{p_j}f_i)=f_i(p_j)$, we have
		\[
		\varepsilon_1\!\left(
		\det(\partial_{p_j}f_i)_{1\le j,i\le N}
		\right)
		=
		\det(f_i(p_j))_{1\le j,i\le N}
		\ne 0,
		\]
		where the inequality follows from \eqref{eq:prime-evaluation-det}.
		Hence $\det(\partial_{p_j}f_i)_{1\le j,i\le N}\ne 0$.
		The conclusion follows from Theorem~\ref{thm:shapiro-sparer} and
		\eqref{eq:C-contained-common-kernel}.
	\end{proof}
	To apply Lemma~\ref{lem:prime-evaluation} to the arithmetic
	representatives of the functions $\zeta^{(r)}(s+a_i)$, it remains to
	prove the existence of distinct primes for which the corresponding
	evaluation determinant is nonzero. To this end, we shall use the linear
	independence of exponential polynomials, the prime
	number theorem and Jensen's formula.
	
	We recall Jensen's formula.
	\begin{theorem}\textup{\cite[Theorem~1.1]{Hayman1964}}
		Let $G$ be analytic in a neighborhood of the closed disk
		$\overline{D(0,R)}$, assume $G(0)\ne0$, and let $z_j$ be the zeros of
		$G$ in $|z|<R$, counted with multiplicity. If $G$ has no zeros on
		$|z|=R$, then
		\begin{equation*}
			\log|G(0)|
			+
			\sum_{|z_j|<R}
			\log\frac{R}{|z_j|}
			=
			\frac1{2\pi}
			\int_0^{2\pi}
			\log|G(Re^{i\theta})|\,d\theta.
		\end{equation*}
	\end{theorem}

	\begin{lemma}
		\label{lem:prime-determinant}
		Let $\alpha_1,\ldots,\alpha_m\in\C$ be pairwise distinct, and let
		$M_1,\ldots,M_m\in\Z_{\geq 0}$. Put
		$N=\sum_{i=1}^{m}(M_i+1)$.
		Then there exist distinct primes $p_1,\ldots,p_N$ such that
		\begin{equation}\label{eq:prime-determinant}
			\det
			\left(
			p_j^{-\alpha_i}(-\log p_j)^k
			\right)_{
				\substack{
					1\leq j\leq N\\
					1\leq i\leq m,\ 0\leq k\leq M_i
			}}
			\neq 0.
		\end{equation}
	\end{lemma}
	
	\begin{proof}
		Suppose, to the contrary, that every determinant of the form
		\eqref{eq:prime-determinant} vanishes.Then the vectors $V(p)=
		\left(
		p^{-\alpha_i}(-\log p)^k
		\right)_{i,k}$ ,where $p$ ranges over all primes, span a proper subspace of $\C^N$. Hence there exist constants $c_{i,k}\in\C$, not all zero, such that
		\begin{equation}\label{eq:prime-linear-relation}
			\sum_{i=1}^{m}\sum_{k=0}^{M_i}
			c_{i,k}p^{-\alpha_i}(-\log p)^k=0
		\end{equation}
		for every prime $p$. Define the exponential polynomial
		\begin{equation}\label{eq:G-exp-polynomial}
			G(z)=
			\sum_{i=1}^{m}\sum_{k=0}^{M_i}
			c_{i,k}(-z)^k e^{-\alpha_i z}.
		\end{equation}
		We first show that $G\not\equiv0$. Suppose that
		\[
		\sum_{i=1}^{m}P_i(z)e^{-\alpha_i z}\equiv0,
		\qquad
		P_i\in\C[z],
		\quad
		\deg P_i\leq M_i.
		\]
		Let $D=d/dz$. For every $j$, repeated differentiation gives
		\[
		(D+\alpha_j)^r
		\bigl(P_j(z)e^{-\alpha_j z}\bigr)
		=
		P_j^{(r)}(z)e^{-\alpha_j z},
		\qquad r\ge0.
		\]
		Since \(\deg P_j\le M_j\), 
		fix \(i\in\{1,\ldots,m\}\), and consider the differential operator
		\[
		L_i
		=
		\prod_{\substack{1\le j\le m\\ j\ne i}}
		(D+\alpha_j)^{M_j+1}.
		\]
		For every \(j\), we have
		\[
		(D+\alpha_j)\bigl(P_j(z)e^{-\alpha_j z}\bigr)
		=
		P_j'(z)e^{-\alpha_j z},
		\]
		and hence, by induction,
		\[
		(D+\alpha_j)^r
		\bigl(P_j(z)e^{-\alpha_j z}\bigr)
		=
		P_j^{(r)}(z)e^{-\alpha_j z}
		\qquad (r\ge0).
		\]
		Since \(\deg P_j\le M_j\), the operator $(D+\alpha_j)^{M_j+1}$annihilates $P_j(z)e^{-\alpha_j z}$. Fix $i$ and apply $L_i=\prod_{j\ne i}(D+\alpha_j)^{M_j+1}$ to the identity above. All terms with $j\ne i$ vanish, yielding
		\[
		0=
		L_i\bigl(P_i(z)e^{-\alpha_i z}\bigr)
		=
		e^{-\alpha_i z}
		\prod_{\substack{1\le j\le m\\ j\ne i}}
		(D+\alpha_j-\alpha_i)^{M_j+1}P_i(z).
		\]
		Thus $\prod_{j\ne i}(D+\alpha_j-\alpha_i)^{M_j+1}P_i=0$. Since $\alpha_j-\alpha_i\ne0$, each factor preserves the degree of every nonzero polynomial. Hence $P_i=0$ for every $i$, contradicting the choice of the coefficients $c_{i,k}$.  
		Finally, if \(c\ne0\), then the operator
		$D+c:\C[z]\to\C[z]$
		is injective. Indeed, if \(P\ne0\) has degree \(d\), then the leading term
		of \((D+c)P\) is \(c\) times the leading term of \(P\), and therefore
		cannot vanish. Since \(\alpha_j-\alpha_i\ne0\) for \(j\ne i\), each operator
		\(D+\alpha_j-\alpha_i\) is injective on \(\C[z]\), and so is their product.
		Consequently,
		$P_i=0$.
		Thus the functions
		\[
		z^k e^{-\alpha_i z},
		\qquad
		1\leq i\leq m,\quad 0\leq k\leq M_i,
		\]
		are linearly independent over $\C$. Since the coefficients $c_{i,k}$
		are not all zero, we conclude that
		$G\not\equiv0$.
		
		Next, we obtain an upper bound for the zero-counting function of $G$ from Jensen's formula and a lower bound from the prime number theorem. 
		
		Let
		$M=\max_{1\leq i\leq m}M_i$ and $A=\max_{1\leq i\leq m}|\alpha_i|$.
		It follows from \eqref{eq:G-exp-polynomial} that, for some constant
		$C>0$,
		\begin{equation}\label{eq:G-growth}
			|G(z)|
			\leq
			C(1+|z|)^M e^{A|z|}.
		\end{equation}
		Let $n_G(R)$ denote the number of zeros of $G$ in $|z|\leq R$, counted
		with multiplicity. Assume first that \(G(0)\neq0\), choose \(R'\in[2R,3R)\) such that \(G\) has no zeros on
		\(|z|=R'\). Applying Jensen's formula  to the disk \(|z|<R'\), we obtain
		\begin{equation}\label{eq:n_G(R)}
			n_G(R)\log 2
			\leq
			\frac{1}{2\pi}\int_0^{2\pi}
			\log\lvert G(R'e^{i\theta})\rvert\,d\theta
			-\log\lvert G(0)\rvert.
		\end{equation}
		By the growth estimate \eqref{eq:G-growth}, we have
		\begin{equation}\label{eq:log|G'|}
			\begin{aligned}
				\log |G(R'e^{i\theta})|
				&\leq \log C+M\log(1+R')+AR'\\
				&\leq \log C+M\log(1+3R)+3AR=O(R).
			\end{aligned}
		\end{equation}
		Consequently, inequalities \eqref{eq:n_G(R)} and \eqref{eq:log|G'|} yield
		\begin{equation}\label{eq:G-zero-upper}
			n_G(R)=O(R).
		\end{equation}
		If $G(0)=0$, let
		$G(z)=z^\mu H(z)$ with $H(0)\ne0$,
		and we can apply Jensen's formula to $H$.
		
		Substituting \(z=\log p\) into \eqref{eq:G-exp-polynomial} and using
		\eqref{eq:prime-linear-relation}, we obtain $G(\log p)=0$
		for every prime $p$. Therefore every prime \(p\leq e^R\) produces a
		zero \(\log p\) of \(G\) in the disk \(|z|\leq R\), and hence $n_G(R)\geq\pi(e^R)$.
		By the prime number theorem,
		\[
		\pi(e^R)\sim\frac{e^R}{R}
		\qquad(R\to\infty).
		\]
		This contradicts the upper bound \(n_G(R)=O(R)\) obtained in
		\eqref{eq:G-zero-upper}. 
	\end{proof}
	
	Combining Lemmas~\ref{lem:prime-determinant} and
	\ref{lem:prime-evaluation}, we obtain
	\[
	\det
	\left(
	\partial_{p_j}u_{i,k}
	\right)\neq0,
	\qquad
	u_{i,k}(n)=n^{-\alpha_i}(-\log n)^k.
	\]
	The Shapiro--Sparer criterion then implies that the arithmetic
	functions \(u_{i,k}\) are algebraically independent over \(\C\). If a polynomial relation over $\C$ among the corresponding analytic Dirichlet series held identically, then in a common right half-plane of absolute convergence it would give a vanishing Dirichlet series. By the uniqueness of Dirichlet coefficients, the corresponding formal Dirichlet series would vanish, a contradiction. Hence the functions
	$\zeta^{(r)}(s+a_i)$ are algebraically independent over \(\C\). It remains to pass from \(\C\) to \(\C(s)\), for which we use the following lemma.
	
	\begin{lemma}
		Let
		\[
		F_j(s)=\sum_{n=1}^{\infty}a_j(n)n^{-s},
		\qquad 1\le j\le N,\]
		be Dirichlet series with finite 
		abscissae 
		of absolute convergence
		\(\sigma_a(F_j)\). Put $\sigma_*=\max_{1\le j\le N}\sigma_a(F_j).$
		Then \(F_1,\ldots,F_N\) are algebraically independent over \(\C\)
		if and only if they are algebraically independent over \(\C(s)\).
	\end{lemma}
	
	\begin{proof}

		Only the nontrivial implication needs to be proved. Assume that
		\(F_1,\ldots,F_N\) are algebraically independent over \(\C\), and suppose,
		to the contrary, that they are algebraically dependent over \(\C(s)\).
		After clearing denominators, there exists a nonzero polynomial
		$P(s,X_1,\ldots,X_N)\in\C[s,X_1,\ldots,X_N]$
		such that $P\bigl(s,F_1(s),\ldots,F_N(s)\bigr)\equiv0$.
		Write
		\[
		P(s,X)
		=
		\sum_{\ell=0}^{d}s^\ell P_\ell(X),
		\qquad
		P_\ell\in\C[X_1,\ldots,X_N],
		\]
		and set
		$H_\ell(s) =
		P_\ell\bigl(F_1(s),\ldots,F_N(s)\bigr).$
		
		For every \(\sigma>\sigma_*\), all the series \(F_j(s)\) converge
		absolutely in the half-plane \(\Re s\geq \sigma\) and we can write \(H_\ell\) into the following form
		\[
		H_\ell(s)
		=
		\sum_{n=1}^{\infty}h_\ell(n)n^{-s},
		\]
		which converges absolutely for \(\Re s>\sigma_*\). Hence
		\[
		0
		=
		\sum_{\ell=0}^{d}s^\ell H_\ell(s)
		=
		\sum_{n=1}^{\infty}Q_n(s)n^{-s},
		\]
		where
		$
		Q_n(s) = \sum_{\ell=0}^{d}h_\ell(n)s^\ell.$
		
		We claim that
		$Q_n\equiv0$ for $n\geq1$.
		Suppose otherwise, and let \(n_0\) be the least integer for which
		\(Q_{n_0}\not\equiv0\). Fix
		$\sigma_0>\sigma_*$.
		For  \(\sigma\geq\sigma_0\), multiplication by \(n_0^\sigma\)
		gives
		\[
		Q_{n_0}(\sigma)
		=
		-
		\sum_{n>n_0}
		Q_n(\sigma)
		\left(\frac{n_0}{n}\right)^\sigma.
		\]
		
		Set $\rho=n_0/(n_0+1)<1$. Since each $H_\ell$ converges
		absolutely at $s=\sigma_0$, there exists a constant $C>0$,
		independent of $\sigma$, such that
		\[
		|Q_{n_0}(\sigma)|
		\le C(1+\sigma)^d\rho^{\sigma-\sigma_0},
		\qquad \sigma\ge\max\{\sigma_0,1\}.
		\]
		Thus $Q_{n_0}(\sigma)\to0$ as $\sigma\to+\infty$,
		contradicting the assumption that $Q_{n_0}$ is a nonzero
		polynomial. Hence $Q_n\equiv0$ for every $n\ge1$.

		It follows that
		$h_\ell(n)=0$ for $n\geq1$ and $0\leq\ell\leq d$,
		and hence
		$H_\ell(s)\equiv0$ for $0\leq\ell\leq d$.
		Therefore
		\[
		P_\ell\bigl(F_1(s),\ldots,F_N(s)\bigr)\equiv0
		\qquad
		(0\leq\ell\leq d).
		\]
		Since \(F_1,\ldots,F_N\) are algebraically independent over \(\C\),
		we obtain
		$P_\ell=0$ for $0\leq\ell\leq d$,
		and hence \(P=0\), a contradiction.
		
		Thus \(F_1,\ldots,F_N\) are algebraically independent over \(\C(s)\).
		The converse follows immediately from \(\C\subset\C(s)\).
	\end{proof}


	\section{Proof of Theorem~\ref{thm:gamma}}
	\label{sec:gamma-proof}
	
	Although Theorem~\ref{thm:gamma} is already implicit in the
	difference Galois theory of Hardouin and Singer
	\cite{HardouinSinger}, we include a short proof for the reader's
	convenience.
	
	\begin{proof}
		
		Let
		\[
		\mathscr P
		=
		\{h\in\mathcal M(\C):h(s+1)=h(s)\},
		\qquad
		K=\mathscr P(s),
		\]
		For $1\le i\le n$, define
		$
		\eta_i(s)=\Gamma(s+b_i),
		\tau_i(s)=\frac{\eta_i'(s)}{\eta_i(s)}
		\ (1\le i\le n).
		$
		By the functional equation of the gamma function,
		\[
		\eta_i(s+1)=(s+b_i)\eta_i(s),
		\]
		and taking logarithmic derivatives gives
		\[
		\tau_i(s+1)-\tau_i(s)=\frac{1}{s+b_i}.
		\]
		We claim that $\tau_1,\ldots,\tau_n$ are differentially algebraically
		independent over $K$. Suppose, to the contrary, that
		they are differentially algebraically dependent over $K$. Then, by
		\cite[Corollary~3.2]{HardouinSinger}, there exist nonnegative integers
		$L_1,\ldots,L_n$, constants $c_{i,m}\in\C$, not all zero, and a rational function
		$g\in\C(s)$ such that
		\begin{equation}\label{eq:HS-short}
			\sum_{i=1}^{n}\sum_{m=0}^{L_i}
			c_{i,m}\partial^m\!\left(\frac{1}{s+b_i}\right)
			=
			g(s+1)-g(s),
		\end{equation}
		where $\partial=d/ds$.
		The rational function on the left is
		\[
		A(s)
		=
		\sum_{i=1}^{n}\sum_{m=0}^{L_i}
		\frac{(-1)^m m!c_{i,m}}{(s+b_i)^{m+1}}.
		\]
		Since
		$b_i-b_j\notin\mathbb Z$ for $i\ne j$;
		the poles arising from different indices $i$ lie in distinct $\mathbb Z$-orbits. Moreover, $A\not\equiv0$. Indeed, choose \(i\) such that $c_{i,m}\ne0$ , with \(m\) maximal.
		Then the pole of order $m+1$ at $-b_i$ cannot be cancelled. Thus every pole orbit occurring in $A$ contains exactly one pole.
		
		This is impossible for a nonzero rational difference
		$g(s+1)-g(s)$.
		Indeed, if $g$ is a polynomial, then $g(s+1)-g(s)$ has no poles. Otherwise, $g$ has at least one pole. If a $\mathbb Z$-orbit
		contains a pole of $g$, then the leftmost and rightmost poles of
		$g$ in that orbit produce two distinct uncancelled poles of
		$g(s+1)-g(s)$ in the same orbit, whereas $A$ has at most one
		pole in each orbit. This contradicts
		\eqref{eq:HS-short}. 
		
		Finally,
		$\tau_i=\frac{\eta_i'}{\eta_i}$,
		so
		\[
		K\langle\tau_1,\ldots,\tau_n\rangle
		\subset
		K\langle\eta_1,\ldots,\eta_n\rangle,
		\]
		while each $\eta_i$ satisfies
		$Y'-\tau_iY=0$.
		Since each $\eta_i$ satisfies a first-order linear differential equation over
		$K\langle\tau_1,\ldots,\tau_n\rangle$, the extension
		$K\langle\eta_1,\ldots,\eta_n\rangle/\allowbreak K\langle\tau_1,\ldots,\tau_n\rangle$
		is differentially algebraic. Hence
		\[
		\dtrdeg_K K\langle\eta_1,\ldots,\eta_n\rangle
		=
		\dtrdeg_K K\langle\tau_1,\ldots,\tau_n\rangle
		=n.
		\]
		Therefore $\eta_1,\ldots,\eta_n$ are differentially algebraically
		independent over $K$. Since $\C(s)\subset K$, the same is true over
		$\C(s)$. Consequently the finite family
		\[
		\mathcal G
		=
		\left\{
		\Gamma^{(q)}(s+b_\nu):
		1\le \nu\le n,\ 0\le q\le N_\nu
		\right\}
		\]
		is algebraically independent over $\C(s)$.
	\end{proof}

	\section{Proof of the main theorem}
	\label{sec:joint-proof}
	
	This section completes the proof of Theorem~\ref{thm:main}. Theorems~\ref{thm:zeta} and~\ref{thm:gamma} proved the algebraic independence of the zeta function family and the gamma function family, respectively. In this section, we further prove that adding the translated derivatives of the zeta function does not lead to any algebraic relationships among the gamma functions.
	\subsection{The zeta-generated difference field}
	We first make a harmless reduction concerning the translation
	parameters of the zeta functions.
	
	On the set $\{a_1,\ldots,a_m\}$, define an equivalence relation by
	\[
	a_i\sim a_j
	\quad\Longleftrightarrow\quad
	a_i-a_j\in\mathbb Z.
	\]
	Choose one representative from each equivalence class, say
	$\widetilde a_1,\ldots,\widetilde a_\ell$,
	and for $1\leq \mu\leq \ell$ put
	\[
	\widetilde M_\mu
	:=
	\max\bigl\{
	M_i:\ a_i-\widetilde a_\mu\in\mathbb Z
	\bigr\}.
	\]
	Since the field considered below contains all integral translates,
	we have
	\[
	\begin{aligned}
		&\mathbb{C}(s)\Bigl(
		\zeta^{(r)}(s+a_i+k):
		1\le i\le m,\ 0\le r\le M_i,\ k\in\mathbb{Z}
		\Bigr) \\
		={}&\mathbb{C}(s)\Bigl(
		\zeta^{(r)}(s+\widetilde{a}_{\mu}+k):
		1\le \mu\le \ell,\ 0\le r\le \widetilde{M}_{\mu},\
		k\in\mathbb{Z}
		\Bigr).
	\end{aligned}
	\]
	Indeed, if $a_i-\widetilde a_\mu\in\mathbb Z$, then
	\[
	\bigl\{
	\zeta^{(r)}(s+a_i+k):k\in\mathbb Z
	\bigr\}
	=
	\bigl\{
	\zeta^{(r)}(s+\widetilde a_\mu+k):k\in\mathbb Z
	\bigr\}.
	\]
	
	Thus, after replacing the original parameters by representatives of
	their classes modulo $\mathbb Z$, replacing the corresponding derivative bounds by their maxima, and relabelling, we may and
	shall assume throughout this section that
	$a_i-a_j\notin\mathbb Z$ for $i\neq j$.
	We then define
	\[
	K_\zeta
	=
	\mathbb C(s)
	\Bigl(
	\zeta^{(r)}(s+a_i+k):
	1\leq i\leq m,\,
	0\leq r\leq M_i,\,
	k\in\mathbb Z
	\Bigr).
	\]
	
	We use the following shift-rigidity property of the zeta-generated field
	$K_\zeta$ to reduce coefficients of algebraic relations from $K_\zeta$ to
	$\mathbb C(s)$.

	\begin{lemma}\label{lem:coefficient-reduction}
		Let $F\in K_\zeta$. Then the following statements hold:
		\begin{enumerate}
			\item If
			\begin{equation*}
				F(s+1)-F(s)\in\C(s),
			\end{equation*}
			then $F\in\C(s)$.
			
			\item If $F\neq0$ and
			\begin{equation*}
				\frac{F(s+1)}{F(s)}\in\C(s),
			\end{equation*}
			then $F\in\C(s)$.
		\end{enumerate}
	\end{lemma}
	
	\begin{proof}
		Since $F$ involves only finitely many
		generators of $K_\zeta$, there exist distinct functions
		\[
		Z_\ell(s)=\zeta^{(r_\ell)}(s+a_{i_\ell}+k_\ell),
		\qquad 1\leq \ell\leq N,
		\]
		where
		$1\le i_\ell\le m$, $0\le r_\ell\le M_{i_\ell}$, and $k_\ell\in\mathbb Z$.
		Let
		$\mathcal C=\{c_\ell=a_{i_\ell}+k_\ell:1\leq\ell\leq N\}$
		be the set of distinct translation parameters occurring among these generators. Then
		$Z_\ell(s)=\zeta^{(r_\ell)}(s+c_\ell)$. For each $c\in\mathcal C$, put
		$L_c=\max\{r_\ell:c_\ell=c\}$.
		Thus all the functions $Z_\ell$ belong to
		\[
		\bigl\{\zeta^{(r)}(s+c):c\in\mathcal C,\ 0\leq r\leq L_c\bigr\}.
		\]
		
		Since
		$
		F\in\mathbb C(s)(Z_1,\ldots,Z_N),
		$
		we may write
		\begin{equation}\label{eq:F-AB}
			F(s)=\frac{A(s)}{B(s)}
		\end{equation}
		where
		$
		A(s)=\sum_\alpha a_\alpha(s)\mathbf Z(s)^\alpha,
		B(s)=\sum_\alpha b_\alpha(s)\mathbf Z(s)^\alpha,
		$
		with $a_\alpha,b_\alpha\in\mathbb C(s)$, and
		\[
		\mathbf Z(s)=(Z_1(s),\ldots,Z_N(s)).
		\]
		
		Choose a sufficiently large positive integer $k$ such that
		$
		\mathcal C\cap(\mathcal C+k)=\varnothing.
		$
		The elements of $\mathcal C\cup(\mathcal C+k)$ are  pairwise distinct. By Theorem~\ref{thm:zeta}, the family
		\[
		\bigl\{\zeta^{(r)}(s+c):c\in\mathcal C,\ 0\leq r\leq L_c\bigr\}
		\cup
		\bigl\{\zeta^{(r)}(s+c+k):c\in\mathcal C,\ 0\leq r\leq L_c\bigr\}
		\]
		is algebraically independent over $\mathbb C(s)$. In particular, the functions in $\mathbf Z(s)$ and
		$\mathbf Z(s+k)$ are jointly algebraically independent over
		$\mathbb C(s)$.
		
		First suppose that
		$
		F(s+1)-F(s)=R(s),
		R(s)\in\mathbb C(s).
		$
		Iterating this relation $k$ times, we obtain
		\begin{equation}\label{eq:additive-k}
			F(s+k)-F(s)
			=
			\sum_{j=0}^{k-1}R(s+j)
			=:R_k(s)\in\mathbb C(s).
		\end{equation}
		Substituting \eqref{eq:F-AB} into \eqref{eq:additive-k} gives
		\begin{equation}\label{eq:additive-cleared}
			A(s+k)B(s)-A(s)B(s+k)
			-R_k(s)B(s)B(s+k)=0.
		\end{equation}
		Since $\mathbf Z(s)$ and $\mathbf Z(s+k)$ are algebraically
		independent over $\mathbb C(s)$, comparing the coefficient of
		$\mathbf Z(s+k)^\beta\mathbf Z(s)^\alpha$
		in \eqref{eq:additive-cleared} yields
		\begin{equation}\label{eq:additive-coeff}
			a_\beta(s+k)b_\alpha(s)
			-a_\alpha(s)b_\beta(s+k)
			-R_k(s)b_\alpha(s)b_\beta(s+k)=0
		\end{equation}
		for all multi-indices $\alpha,\beta$.
		
		Since $B\not\equiv0$, there exists $\beta_0$ such that
		$b_{\beta_0}(s+k)\not\equiv0$. Setting $\beta=\beta_0$ in
		\eqref{eq:additive-coeff}, we obtain
		\begin{equation*}
			a_\alpha(s)=C(s)b_\alpha(s),
			\qquad
			C(s):=
			\frac{a_{\beta_0}(s+k)}
			{b_{\beta_0}(s+k)}
			-R_k(s)
			\in\mathbb C(s).
		\end{equation*}
		Hence $A(s)=C(s)B(s)$, and therefore
		$F(s)=C(s)\in\mathbb C(s)$.
		
		Now suppose that $F\neq0$ and
		\[
		\frac{F(s+1)}{F(s)}
		=\widetilde
		R(s),
		\qquad \widetilde R(s)\in\mathbb C(s)^\times.
		\]
		Iterating this relation $k$ times gives
		\begin{equation}\label{eq:multiplicative-k}
			\frac{F(s+k)}{F(s)}
			=
			\prod_{j=0}^{k-1}\widetilde R(s+j)
			=:\widetilde R_k(s)\in\mathbb C(s)^\times.
		\end{equation}
		Substituting \eqref{eq:F-AB} into \eqref{eq:multiplicative-k}, we obtain
		$
		A(s+k)B(s)-\widetilde R_k(s)A(s)B(s+k)=0.
		$
		Comparing the coefficient of
		$\mathbf Z(s+k)^\beta\mathbf Z(s)^\alpha$
		and using the joint algebraic independence of
		$\mathbf Z(s)$ and $\mathbf Z(s+k)$, we obtain
		\begin{equation}\label{eq:multiplicative-coeff}
			a_\beta(s+k)b_\alpha(s)
			=\widetilde
			R_k(s)a_\alpha(s)b_\beta(s+k)
		\end{equation}
		for all multi-indices $\alpha,\beta$.
		
		Choose $\beta_0$ such that
		$b_{\beta_0}(s+k)\not\equiv0$. If $a_{\beta_0}(s+k)\equiv0$, then
		\eqref{eq:multiplicative-coeff} with $\beta=\beta_0$ gives $a_\alpha\equiv0$ for every $\alpha$, contrary to $F\neq0$. Hence $a_{\beta_0}(s+k)\not\equiv0$. Setting $\beta=\beta_0$ in
		\eqref{eq:multiplicative-coeff}, we obtain
		\[
		a_\alpha(s)=C(s)b_\alpha(s),
		\]
		where
		\[
		C(s)
		=
		\frac{a_{\beta_0}(s+k)}
		{\widetilde R_k(s)b_{\beta_0}(s+k)}
		\in\mathbb C(s).
		\]
		Thus $A(s)=C(s)B(s)$, and hence
		$F(s)=C(s)\in\mathbb C(s)$.
	\end{proof}

	\subsection{Monomial order and block multidegrees}
	
	We next introduce the monomial order and block multidegrees used in
	the proof of Proposition~\ref{prop:main-independence}.
	
	To order the $\Gamma$-monomials occurring below, we impose a
	lexicographic order on the indeterminates
	$Y_{\nu,q}$, $1\leq\nu\leq n$, $0\leq q\leq N_\nu$,
	by declaring
	$Y_{\mu,p}>Y_{\nu,q}$
	if $p>q$, or if $p=q$ and $\mu<\nu$.
	Here $\mu<\nu$ refers only to the prescribed ordering of the indices
	and does not impose any ordering on the complex numbers
	$b_1,\ldots,b_n$.
	
	Let $\succ$ denote the induced lexicographic order on monomials.
	For a nonzero polynomial $P\in K_\zeta[\mathbf Y]$, where
	\[
	\mathbf Y=\bigl(Y_{\nu,q}\bigr)_
	{\substack{1\leq \nu\leq n\\0\leq q\leq N_\nu}},
	\]
	we denote by $\operatorname{LM}(P)$ its leading monomial with respect
	to this order. If
	\[
	\operatorname{LM}(P)
	=
	\prod_{\nu=1}^n
	\prod_{q=0}^{N_\nu}
	Y_{\nu,q}^{\,j_{\nu,q}},
	\]
	then the exponent vector
	\[
	\bigl(j_{\nu,q}\bigr)_
	{\substack{1\leq \nu\leq n\\0\leq q\leq N_\nu}},
	\]
	with its components arranged according to the above ordering of the
	variables, will be called the \emph{height} of $P$.
	Heights are compared using the corresponding lexicographic order.
	
	For a monomial
	\[
	M=
	\prod_{\nu=1}^n
	\prod_{q=0}^{N_\nu}
	Y_{\nu,q}^{\,i_{\nu,q}},
	\]
	we define its degree in the $\nu$-th block by
	\[
	\deg_\nu M
	:=
	\sum_{q=0}^{N_\nu} i_{\nu,q},
	\qquad
	1\leq \nu\leq n.
	\]
	The vector
	\[
	\operatorname{mdeg}(M)
	:=
	\bigl(\deg_1 M,\ldots,\deg_n M\bigr)
	\in \mathbb Z_{\geq 0}^{\,n}
	\]
	is called the \emph{block multidegree} of $M$.
	
	A polynomial is said to be \emph{block-multihomogeneous} of
	multidegree
	$\mathbf d=(d_1,\,\ldots,d_n)$
	if every monomial occurring in it has block multidegree $\mathbf d$.
	Accordingly, every polynomial $P\in K_\zeta[\mathbf Y]$ admits a unique
	decomposition
	\[
	P=\sum_{\mathbf d} P_{\mathbf d},
	\]
	where each $P_{\mathbf d}$ is block-multihomogeneous of multidegree
	$\mathbf d$, and only finitely many $P_{\mathbf d}$ are nonzero.
	
	We shall repeatedly use the fact that the substitutions arising from
	the functional equation of the gamma function are linear and
	homogeneous within each block. Consequently, they preserve block
	multidegrees. Moreover, because $Y_{\nu,q}$ is replaced only by a
	linear combination of $Y_{\nu,q}$ and variables $Y_{\nu,r}$ with
	$r<q$, these substitutions are triangular with respect to the above
	lexicographic order.

	To establish the joint algebraic independence, it suffices to prove that any algebraic relation among the elements of 	$\mathcal G$ over $K_\zeta$
	implies one over $\C(s)$, which contradicts Theorem \ref{thm:gamma}.

	\begin{proposition}
		\label{prop:main-independence}
		Under the assumptions of Theorem~\ref{thm:main}, the family
		$\mathcal G$ is algebraically independent over $K_\zeta$.
	\end{proposition}
	\begin{proof}
		Let
		\begin{equation*}
			\mathcal S
			:=
			\left\{
			P\in K_\zeta[\mathbf Y]:
			P\left(
			\left(\Gamma^{(q)}(s+b_\nu)\right)_{\nu,q}
			\right)\equiv0
			\right\}.
		\end{equation*}
		Assume that $\mathcal S\neq\{0\}$. Choose
		$Q\in\mathcal S\setminus\{0\}$ such that $Q$ has minimal height.
		Write
		\begin{equation*}
			Q(\mathbf Y)
			=
			\sum_i \phi_i(s)M_i,
			\qquad
			\phi_i(s)\in K_\zeta,
		\end{equation*}
		and let
		$\phi_{\mathbf j}(s)M_{\mathbf j}$
		be the leading term of $Q$, where
		\begin{equation*}
			\mathbf j=(j_{\nu,q}),\qquad
			M_{\mathbf j}
			=
			\prod_{\nu=1}^n\prod_{q=0}^{N_\nu}
			Y_{\nu,q}^{j_{\nu,q}},
			\qquad
			\phi_{\mathbf j}(s)\neq0.
		\end{equation*}
		
		For each $1\leq \nu\leq n$, put
		\begin{equation*}
			d_\nu^*
			=
			\sum_{q=0}^{N_\nu}j_{\nu,q}.
		\end{equation*}
		Thus $d_\nu^*$ is the total degree of $M_{\mathbf j}$ in the
		variables $Y_{\nu,0},\ldots,Y_{\nu,N_\nu}$.

		Since \(Q\in\mathcal{S}\), we have 
		\[
		Q\!\left(
		\bigl(\Gamma^{(q)}(s+b_\nu)\bigr)_{\nu,q}
		\right)\equiv0.
		\]
		Applying the shift \(s\mapsto s+1\) to this identity and using
		\[
		\Gamma^{(q)}(s+b_\nu+1)
		=(s+b_\nu)\Gamma^{(q)}(s+b_\nu)
		+q\Gamma^{(q-1)}(s+b_\nu),
		\]
		yields
		\[
		T\!\left(
		\bigl(\Gamma^{(q)}(s+b_\nu)\bigr)_{\nu,q}
		\right)\equiv0,
		\]
		where \(T\) is defined by
		\begin{equation}\label{eq:T-expanded}
			T(\mathbf Y)
			=
			\sum_{\mathbf i}\phi_{\mathbf i}(s+1)
			\prod_{\nu=1}^{n}\prod_{q=0}^{N_\nu}
			\left(
			(s+b_\nu)Y_{\nu,q}+qY_{\nu,q-1}
			\right)^{i_{\nu,q}},
		\end{equation}
		In the recurrence relation and the definition of \(T\), the terms
		\(q\Gamma^{(q-1)}(s+b_\nu)\) and \(qY_{\nu,q-1}\), respectively,
		are omitted when \(q=0\). Hence \(T\in\mathcal{S}\).

		Thus, the leading coefficient of $T$ is
		$\phi_{\mathbf j}(s+1)\prod_{\nu=1}^{n}(s+b_\nu)^{d_\nu^*}$. Set
		\[
		R(s):=
		\frac{\phi_{\mathbf j}(s+1)}{\phi_{\mathbf j}(s)}
		\prod_{\nu=1}^{n}(s+b_\nu)^{d_\nu^*}
		\in K_\zeta.
		\]
		Then
		\[
		H(\mathbf Y)
		=
		T(\mathbf Y)-R(s)Q(\mathbf Y)\in\mathcal S.
		\]
		Moreover, either \(H\equiv 0\), or \(H\) has strictly smaller height than \(Q\).
		By the minimality of \(Q\), we must therefore have \(H\equiv 0\). Hence
		\begin{equation}\label{eq:T=RQ}
			T=RQ.
		\end{equation}

		Decompose $Q$ according to the block multidegree:
		\[
		Q=\sum_{\mathbf d\in \mathcal D}Q_{\mathbf d},
		\]
		where $\mathcal D$ is the finite set of multidegrees occurring in $Q$.
		Since the substitution in \eqref{eq:T-expanded} is linear and homogeneous
		within each block, it preserves every block degree. Comparing the components
		of each multidegree in \eqref{eq:T=RQ}, we obtain
		\begin{equation}\label{eq:component-relation}
			T_{\mathbf d}
			=
			R Q_{\mathbf d}
			\qquad
			(\mathbf d\in\mathcal D).
		\end{equation}
		
		Let \(\phi_{\mathbf d}(s)\) be the leading coefficient of
		\(Q_{\mathbf d}\), and put
		\[
		A_{\mathbf d}(s)
		=
		\prod_{\nu=1}^{n}(s+b_\nu)^{d_\nu}.
		\]
		Comparing the leading coefficients in
		\eqref{eq:component-relation}, we obtain
		\begin{equation}\label{eq:leading-component}
			\phi_{\mathbf d}(s+1)A_{\mathbf d}(s)
			=
			R(s)\phi_{\mathbf d}(s).
		\end{equation}
		Fix $\mathbf d_0 \in \mathcal D$. Dividing \eqref{eq:leading-component}  for $\mathbf d$ by the
		corresponding identity for $\mathbf d_0$, we obtain
		\[
		\frac{F_{\mathbf d}(s+1)}{F_{\mathbf d}(s)}
		=
		\frac{A_{\mathbf d_0}(s)}
		{A_{\mathbf d}(s)}
		\in\mathbb C(s)^\times,
		\]
		where
		$
		F_{\mathbf d}(s)
		=
		\phi_d(s)/\phi_{d_0}(s).
		$
		By Lemma~\ref{lem:coefficient-reduction},
		\begin{equation}\label{eq:leading-ratio-rational}
			\frac{\phi_{\mathbf d}(s)}
			{\phi_{\mathbf d_0}(s)}
			\in\mathbb C(s)
			\qquad
			(\mathbf d\in\mathcal D).
		\end{equation}
		Define 
		$ P_{\mathbf d} =Q_{\mathbf d}/\phi_{\mathbf d}. $
		Then $P_{\mathbf d}$ has leading coefficient $1$. 
		For $1\leq\nu\leq n$ and $0\leq q\leq N_\nu$, define 
		\[
		\mathcal U_s(Y_{\nu,q}) 
		= 
		Y_{\nu,q} 
		+ 
		\frac{q}{s+b_\nu}Y_{\nu,q-1}, 
		\qquad 
		Y_{\nu,-1}=0. 
		\]
		Extend $\mathcal U_s$ multiplicatively and $K_\zeta$-linearly to $K_\zeta[\mathbf Y]$, acting trivially on the coefficients. The substitution $\mathcal{U}_s$ is triangular in each block. Moreover,
		it is linear and homogeneous within each block and therefore preserves
		the multidegree $\mathbf d$. 
		
		Let $\sigma$ act on $K_\zeta$ by $\sigma(c)(s)=c(s+1)$, and let $P_{\mathbf d}^{\sigma}$ be obtained from $P_{\mathbf d}$ by 
		applying $\sigma$ to each coefficient. Since $Q_{\mathbf d}$ 
		has multidegree $\mathbf d$, we have
		\[
		T_{\mathbf d}(\mathbf Y)
		=
		\phi_{\mathbf d}(s+1)
		A_{\mathbf d}(s)
		P_{\mathbf d}^{\sigma}
		\bigl(\mathcal U_s(\mathbf Y)\bigr),
		\]
		where
		$
		A_{\mathbf d}(s)
		=
		\prod_{\nu=1}^{n}(s+b_\nu)^{d_\nu}.
		$
		Indeed, in the $\nu$-th block we factor out $(s+b_\nu)^{d_\nu}$ from
		the substitution
		\[
		Y_{\nu,q}
		\longmapsto
		(s+b_\nu)Y_{\nu,q}+qY_{\nu,q-1}.
		\]
		On the other hand, by \eqref{eq:component-relation},
		\[
		T_{\mathbf d}(\mathbf Y)
		=
		R(s)Q_{\mathbf d}(\mathbf Y)
		=
		R(s)\phi_{\mathbf d}(s)P_{\mathbf d}(\mathbf Y).
		\]
		Hence, by \eqref{eq:leading-component},
		\[
		\phi_{\mathbf d}(s+1)A_{\mathbf d}(s)
		=
		R(s)\phi_{\mathbf d}(s),
		\]
		and therefore
		\begin{equation}\label{eq:normalized-component} 
			P_{\mathbf d}^{\sigma} 
			\bigl(\mathcal U_s(\mathbf Y)\bigr) 
			= 
			P_{\mathbf d}(\mathbf Y).  
		\end{equation} 
		
		Write 
		\[
		P_{\mathbf d} 
		= 
		\sum_{M\in\mathscr M_{\mathbf d}}c_M(s)M, 
		\] 
		where \(\mathscr M_{\mathbf d}\) is the finite set of monomials of 
		multidegree $\mathbf d$. Since the leading coefficient of 
		$P_{\mathbf d}$ is $1$, the coefficient of $\operatorname{LM}(P_{\mathbf d})$ is 
		in $\mathbb C(s)$. 
		
		Moreover, the triangularity of $\mathcal{U}_s$ yields
		\[
		\mathcal{U}_s(M)
		=
		M+\sum_{L\prec M}u_{M,L}(s)L,
		\qquad
		u_{M,L}(s)\in\mathbb{C}(s).
		\]
		Consequently,
		\[
		\begin{aligned}
			P_{\mathbf d}^{\sigma}
			\bigl(\mathcal U_s(\mathbf Y)\bigr)
			&=
			\sum_{L\in\mathscr M_{\mathbf d}}
			c_L(s+1)\mathcal U_s(L)\\
			&=
			\sum_{L\in\mathscr M_{\mathbf d}}
			c_L(s+1)
			\left(
			L+\sum_{M\prec L}u_{L,M}(s)M
			\right).
		\end{aligned}
		\]
		Hence, for any fixed $M\in\mathscr M_{\mathbf d}$, the coefficient
		of $M$ in the left-hand side of \eqref{eq:normalized-component} is
		\[
		c_M(s+1)
		+
		\sum_{L\succ M}
		u_{L,M}(s)c_L(s+1).
		\]
		Indeed, the first term arises from the leading term $M$ of
		$\mathcal{U}_s(M)$, whereas the remaining terms arise from those
		monomials $L\succ M$ whose triangular expansions contain $M$.

		Comparing the coefficient of \(M\in\mathscr M_{\mathbf d}\) in 
		\eqref{eq:normalized-component}, we obtain 
		\begin{equation}\label{eq:coefficient-difference} 
			c_M(s+1)-c_M(s) 
			= 
			- 
			\sum_{L\succ M} 
			u_{L,M}(s)c_L(s+1). 
		\end{equation} 
		
		We now proceed by descending induction with respect to the fixed monomial
		order. For the leading monomial, the corresponding coefficient is $1$.
		Suppose that $c_L\in\C(s)$ for every $L\succ M$. Then the right-hand side of 
		\eqref{eq:coefficient-difference} belongs to $\C(s)$.  
		Lemma~\ref{lem:coefficient-reduction} therefore yields 
		$c_M(s)\in\mathbb C(s)$.
		The induction therefore shows that
		\begin{equation}\label{eq:normalized-rational}
			P_{\mathbf d}\in\mathbb C(s)[\mathbf Y]
			\qquad
			(\mathbf d\in\mathcal D).
		\end{equation}
		
		By \eqref{eq:leading-ratio-rational} and
		\eqref{eq:normalized-rational},
		\[
		\frac{Q}{\phi_{\mathbf d_0}}
		=
		\sum_{\mathbf d\in\mathcal D}
		\frac{\phi_{\mathbf d}}{\phi_{\mathbf d_0}}
		P_{\mathbf d}
		\in\mathbb C(s)[\mathbf Y]\setminus\{0\}.
		\]
		Moreover,
		\[
		\frac{Q}{\phi_{\mathbf d_0}}
		\left(
		\left(\Gamma^{(q)}(s+b_\nu)\right)_{\nu,q}
		\right)
		\equiv 0.
		\]
		Thus we obtain a nonzero algebraic relation among the elements of
		$\mathcal G$ over $\mathbb C(s)$, contradicting Theorem~\ref{thm:gamma}. Hence
		$\mathcal S=\{0\}$, and $\mathcal G$ is algebraically independent over
		$K_\zeta$.
	\end{proof}

	\begin{proof}[Proof of Theorem~\ref{thm:main}]
		By Theorem~\ref{thm:zeta}, $\mathcal Z$ is algebraically independent
		over $\C(s)$. Moreover, Proposition~\ref{prop:main-independence} shows
		that $\mathcal G$ is algebraically independent over $K_\zeta$. Since
		$\C(s)(\mathcal Z)\subseteq K_\zeta$,
		it follows that $\mathcal G$ is algebraically independent over
		$\C(s)(\mathcal Z)$. Hence $\mathcal Z\cup\mathcal G$ is algebraically
		independent over $\C(s)$.
	\end{proof}

	\section*{Acknowledgements}
	The authors thank Jiaxing Huang, Tuen Wai Ng and Qiongyan Wang
	for many helpful discussions over the years.
	
	\section*{Funding}
	Diego Marques was supported by the Brazilian National Council
	for Scientific and Technological Development (CNPq)
	[grant number 304467/2023-5];
	Xiao Yao was supported by the National Natural Science
	Foundation of China [grant number 12371074]
	and the Fundamental Research Funds for the Central Universities
	[grant number 63263084].

	\section*{Data availability}
	No data was used for the research described in the article.

	\section*{Declaration of generative AI and AI-assisted technologies in the manuscript preparation process}
	
	In July 2026, in the course of proving the main theorem,
	the authors used GPT-5.6 to assist with the literature
	search, which brought the work of Shapiro and
	Sparer~\cite{ShapiroSparer} to their attention. GPT-5.6 was also used to assist with the preparation and revision of the manuscript, the first version of which was completed in August 2026, and to check the mathematical arguments. The authors take full responsibility for the mathematical
	content and final presentation of the paper.

\end{document}